\documentclass{article}
\usepackage{amsmath}
\usepackage{amsthm}
\usepackage{amssymb}
\usepackage{textcomp}
\usepackage{gensymb} 
\usepackage{fullpage}
\usepackage{graphicx}
\usepackage{tikz} 
\usepackage{parskip}
\usepackage{fancyhdr} 
\usepackage{hyperref}

\newcommand{\R}{\mathbb{R}}
\newcommand{\N}{\mathbb{N}}
\newcommand{\Z}{\mathbb{Z}}

\newcommand{\C}{\mathcal{C}}
\newcommand{\F}{\mathcal{F}}
\newcommand{\conv}{\operatorname{conv}}

\newcommand{\ehr}{\text{ehr}}
\DeclareMathOperator{\col}{col}

\DeclareMathOperator{\codeg}{codeg}
\renewcommand{\S}{\mathcal{S}}

\newtheorem{thm}{Theorem}[section]
\newtheorem{cor}[thm]{Corollary}
\newtheorem{lem}[thm]{Lemma}
\newtheorem{prop}[thm]{Proposition}

\theoremstyle{definition}
\newtheorem{conj}[thm]{Conjecture}
\newtheorem{defin}[thm]{Definition}
\newtheorem{ex}[thm]{Example}
\newtheorem{rmk}[thm]{Remark}

\newtheorem{question}[thm]{Question}

\usepackage[backend=biber,isbn=false,url=true,doi=false,maxbibnames=99,style=alphabetic]{biblatex} 
\newtheorem{innercustomtheorem}{Theorem}
\newenvironment{numthm}[1]
{\renewcommand\theinnercustomtheorem{#1}\innercustomtheorem}
  {\endinnercustomtheorem}
\newtheorem{innercustomconj}{Conjecture}
\newenvironment{numconj}[1]
{\renewcommand\theinnercustomconj{#1}\innercustomconj}
  {\endinnercustomconj}

\title{Lattice points in convex combinations of polytopes}
\author{Juliet Whidden\thanks{School of Mathematics, Georgia Institute of Technology, Atlanta, GA. Email: jwhidden6@gatech.edu}}
\date{\today}

\begin{document}

\maketitle




\begin{abstract}
We study the existence of interior lattice points in integral polytopes and whether this property is closed under convex combinations that preserve integrality.  
We prove that it does for all 2-dimensional and 3-dimensional polytopes and for any set of polytopes of the form $P_A(\mathbf b)=\{\mathbf x\in \mathbb{R}^d \mid A\mathbf x\leq \mathbf b\}$ with $A$ unimodular. 
The existence of interior lattice points is equivalent to the condition that the degree of the $h^*$-polynomial of $P$ is equal to the dimension of $P$, so we approach this problem by studying the ``degree $\geq k$ regions'' of vectors $\mathbf b\in \mathbb{Z}^n$ such that $\operatorname{deg}\left(h^*_{P_A(\mathbf b)}\right)\geq k$.  
We provide an algebraic description of these degree regions that specializes to the set of integral points in a translated polyhedral cone when $A$ is unimodular.  Finally, we apply these results to the class of alcoved polytopes to characterize their degrees both algebraically and geometrically.

\end{abstract}




\section{Introduction}\label{sec: intro}

This paper revolves around the following question regarding convex combinations of integral polytopes with interior lattice points. 

\begin{question} \label{question}
Let $P_1,\dots, P_s$ be integral polytopes, each containing interior lattice points.  
Let $0\leq \alpha_i\leq 1$ for $i\in[s]$ with $\alpha_1+\cdots+\alpha_s=1$ such that the convex combination $P=\alpha_1 P_1+\cdots + \alpha_sP_s$ is also an integral polytope.  Does $P$ necessarily also contain an interior lattice point?
\end{question}

This question is motivated by Ehrhart theory and $h^*$-polynomials.  The \textbf{codegree}, $\codeg(P)$, of an integral $d$-polytope $P$ is defined as the minimum dilation factor $k\in \N$ such that $kP$ contains an interior lattice point.  
The \textbf{degree}, $\deg(P)$, of $P$ is defined as the degree of its $h^*$-polynomial, which is the numerator of its Ehrhart series $$\sum_{t\geq 0}\#(tP\cap \Z^d)z^t= \frac{h^*_P(z)}{(1-z)^{d+1}}.$$  
In 1967, Ehrhart proved that the \textbf{Ehrhart polynomial} $\ehr_P(t)=\#(tP\cap \Z^d)$ is a polynomial in $t$ of degree $d,$ and the \textbf{$h^*$-polynomial} $h^*_P(z)$ is a polynomial in $z$ of degree at most $d$ \cite{ehrhart67}.
Thus $$0\leq \deg(P)\leq d$$ for all $d$-dimensional integral polytopes $P,$ which is minimized at $\deg(P)=0$ if and only if $P$ is a unimodular simplex \cite{BatyrevNill06}. 
Degree and codegree have the following relationship, proven using Ehrhart-Macdonald Reciprocity.

\begin{prop}[\cite{batyrev}]\label{codegree prop} For any $d$-dimensional integral polytope $P,$ $\deg(P)=d+1-\codeg(P).$
\end{prop}

This opens up a useful interpretation of degree connecting Ehrhart theory to other areas of research in discrete geometry.  
All ``sufficiently large'' polytopes have interior lattice points, so the \textit{expected} or \textit{generic} degree of a $d$-polytope is $d.$
Polytopes with no interior lattice points are called \textbf{hollow}, and have been studied extensively (e.g. \cite{nill2011projecting}, \cite{maximal_hollow_3dim}, \cite{Codenotti2018HollowPO}).  
By Proposition \ref{codegree prop}, an integral $d$-polytope drops degree from the expected value of $d$ if and only if it is hollow.

In Sections \ref{sec: 2d case} and \ref{sec: 3d case}, we use prior classifications of hollow polytopes of dimension 2 and 3, respectively, to answer Question \ref{question} affirmatively in these dimensions with the following results.

\begin{numthm}{\ref{thm: 2d convexity}}
Any integral convex combination of 2-dimensional integral polytopes containing interior lattice points also contains an interior lattice point.
\end{numthm}

\begin{numthm}{\ref{thm: 3d convexity}}
Any integral convex combination of 3-dimensional integral polytopes containing interior lattice points also contains an interior lattice point.
\end{numthm}

In dimensions $d\geq 4,$ there is no known complete classification of hollow polytopes. Instead, we use Proposition \ref{codegree prop} to interpret Question \ref{question} as asking whether integral convex combinations of full-degree integral polytopes remain full-degree.
We approach this problem by considering the degrees of full-dimensional integral polytopes of the form 
$$P_A(\mathbf b):=\{\mathbf x\in \R^d\mid A \mathbf x \leq \mathbf b\}$$ for a fixed matrix $A\in \Z^{n\times d}$ and varying $\mathbf b \in \Z^n,$ parameterized by the \textbf{support cone}$$\S(A) := \{\mathbf b\in \Z^n \mid P_A(\mathbf b) \text{ is an integral polytope and each hyperplane $A_i\mathbf x = b_i$ supports $P_A(\mathbf b)$}\}.$$
We also generalize Question \ref{question} to study convexity properties of each degree region $$\S^{\geq k}(A) := \{\mathbf b\in \S(A) \mid \deg(P_A(\mathbf b))\geq k\}.$$ 
Since defining the degree of a polytope $P$ requires $P$ to be integral, we must relax the definition of convexity to only consider convex combinations of elements in $\S(A)$ whose corresponding polytope is integral. 
Given sets $A\subseteq B$, we say $A$ is \textbf{convex relative to $B$} if for every convex combination $a=\alpha_1a_1+\dots +\alpha_sa_s$ with $a_i\in A$, $0\leq \alpha_i\leq 1$ for all $i\in[s]$ and $\alpha_1+\dots+\alpha_s=1$, if $a\in B$ then $a\in A.$  More concisely, this means $\conv(A)\cap B=A.$

We conjecture that each set $\S^{\geq k}(A)$ is convex relative to $\S(A)$.  If true, this would imply an affirmative answer to Question \ref{question} (Statement (ii) below) and the latter more general Statement (iii). 

\begin{conj} \label{convex conj} \leavevmode

\begin{enumerate} 
\item[(i)] For any matrix $A\in \Z^{n\times d}$ and degree $k\in\{0,\dots, d\}$, the set $\S^{\geq k}(A)$ is convex relative to $\S(A).$
\item[(ii)] The set of integral $d$-polytopes with interior lattice points is convex relative to the set of all integral $d$-polytopes.
\item [(iii)] The set of $d$-polytopes that are integral and have interior lattice points up to translation is convex relative to the set of all $d$-polytopes that are integral up to translation.
\end{enumerate}
\end{conj}

In Section \ref{sec: degree regions}, we give an algebraic description of each region $\S^{\geq k}(A)$ for any matrix $A$ and prove the relationship between these three conjectures.  As previously mentioned, we then prove Conjecture \ref{convex conj} (ii) for $d=2$ and $d=3$ in Sections \ref{sec: 2d case} and \ref{sec: 3d case}, respectively.  We also show that these results imply Statements (i,iii) when $d=2$ and Statement (iii) when $d=3.$

In Section \ref{sec: unimodular case}, we show that the algebraic description for $\S^{\geq k}(A)$ specializes to the set of integral points in a translated polyhedral cone when $A$ is unimodular, proving Conjecture \ref{convex conj} (i).  We also prove the following stronger non-integral version of convexity in the unimodular case. 

\begin{numthm}{\ref{thm: unimodular combinations}}
Let $A\in \Z^{n\times d}$ be unimodular. Any convex combination of integral polytopes of the form $P_A(\mathbf b)$ containing interior lattice points also contains an interior lattice point.
\end{numthm}

Finally, in Section \ref{sec: alcoved}, we apply these results to the class of alcoved polytopes to find a concrete characterization of their degrees with both algebraic and geometric interpretations.




\section{Degree regions of polytopes \label{sec: degree regions}}

Throughout this section, assume $A\in \Z^{n\times d}$ is an integral matrix such that $$P_A(\mathbf b)=\{\mathbf x\in \R^d\mid A \mathbf x \leq \mathbf b\}$$ is a bounded polytope for every $\mathbf b = (b_1,\dots,b_n)\in \Z^n.$ 
For different choices of $\mathbf b\in \Z^n,$ the polytopes $P_A(\mathbf b)$ may be of different combinatorial types and may not be integral. 
We say a $d$-polytope is \textbf{integral} or a \textbf{lattice polytope} if each of its vertices is in $\Z^d.$  

Recall that the \textbf{support cone} of $A$ is defined as the set of vectors $\mathbf b\in \Z^n$ such that $P_A(\mathbf b)$ is integral and each hyperplane $A_i\mathbf x= b_i$ supports $P_A(\mathbf b).$  There is a unique such vector for each polytope of this form, so we may identify $\mathbf b\in \S(A)$ with $P_A(\mathbf b).$  The support cone is also equal to the set of points corresponding to integral polytopes within the secondary fan of the vector configuration given by the rows of $A.$  This fan is subdivided into \textbf{type cones} or  \textbf{deformation cones}, which correspond to combinatorial types of polytopes of the form $P_A(\mathbf b)$.  Within each type cone of the secondary fan, the support cone $\S(A)$ can be described as an intersection of lattices, given below.

\begin{prop} \label{prop: integral support cone}
Fix a matrix $A\in \Z^{n\times d}$ and a type cone $\mathcal C$. Let  $v_1(\mathbf b),\dots v_r(\mathbf b)$ be the vertices of $P_A(\mathbf b)$ for any $\mathbf b\in \mathcal C ^\circ.$ 
For $i\in[r],$ let $A_i$ be a $d\times d$ submatrix of $A$ consisting of $d$ independent rows whose corresponding faces contain $v_i(\mathbf b)$ for all $\mathbf b\in \mathcal C,$ and let $\mathbf b_i \in \Z^n$ contain each entry of $\mathbf b$ corresponding to a row of $A_i.$  
Then $$\S(A)\cap\mathcal C =  \bigcap_{i=1}^r \{\mathbf b\in\mathcal C\cap \Z^n \mid A_i^{-1}\mathbf b_i\in \Z^d\}.$$   
\end{prop}
\begin{proof}
Within the type cone $\C,$ a polytope $P_A(\mathbf b)$ is integral if and only if each $ v_i(\mathbf b) = A_i^{-1}\mathbf b_i\in \Z^d.$
\end{proof}

Taking the union of $\S(A)\cap \C$ over each type cone then gives the  support cone $\S(A)$. 

We also use the following more general parameterizations of polytopes $P_A(\mathbf b)$, which no longer require every hyperplane $A_i\mathbf x= b_i$ to support $P_A(\mathbf b),$ and hence are also no longer uniquely determined from a polytope.
Define the \textbf{feasibility cone} of $A$ as $$\mathcal{F}(A)=\{\mathbf b\in \R^n \mid P_A(\mathbf b) \neq \emptyset\},$$ and define the \textbf{integral feasibility cone} of $A$ as $$\mathcal{F}_{\Z}(A)=\{\mathbf b\in \R^n\mid  P_A(\mathbf b)\cap \Z^d\neq \emptyset\}.$$
Since each polytope $P_A(\mathbf b)$ with $\mathbf b\in \S(A)$ is integral and nonempty, we have $$\S(A)\subseteq \F_\Z(A)\subseteq \F(A).$$
These sets also have the following descriptions in terms of the column space of $A$.  Here, we use the notation $\col_\R(A)=\{A\mathbf x:\mathbf x\in \R\}$ and $\col_\Z(A)=\{A\mathbf x:\mathbf x\in \Z\}.$

\begin{prop} \label{prop: feasibility cones}
For any matrix $A\in \Z^{n\times d},$ $\F(A)= \col_\R(A)+\R_{\geq 0}^n$ and $\F_\Z(A)=\col_\Z(A)+\R^n_{\geq 0}.$  
\end{prop}
\begin{proof}
Let $\mathbf b\in \R^n$. 
Then $\mathbf b\in \F(A)$ if and only if there exists some  $\mathbf x\in \R^d $ such that $A\mathbf x \leq \mathbf b.$  
This exists if and only if $\mathbf b = A\mathbf x + \mathbf r$ for some $\mathbf x\in \R^d$ and  $\mathbf r\geq 0,$ i.e. $\mathbf b \in \col_\R(A)+\R_{\geq 0}^n.$  
The same argument holds for $\F_\Z(A)$ if we restrict to $\mathbf x\in \Z^d$ instead of $\mathbf x\in \R^d$.
\end{proof}

We now use the integral feasibility cone to describe the regions $\S^{\geq k}(A)$ of vectors $\mathbf b\in \S(A)$ such that $P_A(\mathbf b)$ has degree at least $k$.

\begin{thm}\label{thm: deg >= k set}
Fix a matrix $A\in \Z^{n\times d}$ and degree $k\in\{0,\dots,d\}.$  
Then  $$\S^{\geq k}(A) = \S(A) \cap \Bigg(\frac{1}{d-k+1}\Big(\F_\Z(A)+\mathbf 1\Big)\Bigg).$$
\end{thm}

\begin{proof}
We first prove the $k=d$ case.  
Let $\mathbf b\in \S(A).$  
Then 
\begin{align*}
\deg(P_A(\mathbf b)) \geq d 
& \iff \codeg(P_A(\mathbf b)) = 1\\ 
& \iff (P_A(\mathbf b))^\circ \cap \Z^d\neq \emptyset \\
& \iff A \mathbf x< \mathbf b \text{ has an integral solution} \\
& \iff A \mathbf x\leq \mathbf {b-1} \text{ has an integral solution} \\
&  \iff \mathbf{b-1} \in \F_\Z(A). \\
& \iff \mathbf{b} \in \F_\Z(A)+\mathbf 1.
\end{align*} 
Now let $0\leq k<d.$  
Then for $\mathbf b \in \S(A),$ $P_A(\mathbf b)$ has degree at least $k$ if and only if $$(d-k+1)P_A(\mathbf{b})=P_A\big((d-k+1)\mathbf b\big)$$ has an interior lattice point.  
By the $k=d$ case above, this is true if and only if \begin{align*}
& (d-k+1)\mathbf b\in \F_\Z(A)+\mathbf 1.   \qedhere
\end{align*} 
\end{proof}

Recall the following conjecture on the relative convexity of these degree regions and the related conjectures regarding interior lattice point containment.  

\begin{numconj}{\ref{convex conj}}  

\leavevmode

\begin{enumerate} 

    \item[(i)] For any matrix $A\in \Z^{n\times d}$ and degree $k\in\{0,\dots, d\}$, the set $\S^{\geq k}(A)$ is convex relative to $\S(A).$

    \item[(ii)] The set of integral $d$-polytopes with interior lattice points is convex relative to the set of all integral $d$-polytopes.

    \item [(iii)] The set of $d$-polytopes that are integral and have interior lattice points up to translation is convex relative to the set of all $d$-polytopes that are integral up to translation.

\end{enumerate}
\end{numconj}

Although related, we must distinguish between convexity properties of vectors $\mathbf b\in \S(A)$ and convexity of their associated polytopes $P_A(\mathbf b)$.  We always have the containment
\begin{equation} \label{eqn convex relation}
\alpha_1P_A(\mathbf b_1)+\dots + \alpha_sP_A(\mathbf b_s)\subseteq P_A(\alpha_1\mathbf b_1+\dots+\alpha_s\mathbf b_s), 
\end{equation}
but these polytopes are not always equal and do not satisfy the same integrality if the $P_A(\mathbf b_i)$ are of different combinatorial types.  However, these conjectures satisfy the following relationship. 

\begin{prop}\label{prop: conj equiv}
Statement (i) of Conjecture \ref{convex conj} implies Statements (ii) and (iii), which are equivalent.
\end{prop}

\begin{proof}
Suppose Statement (i) is true. Let $P=\sum_{i=1}^s \alpha_iP_i$ be an integral convex combination of integral $d$-polytopes $P_1,\dots, P_s$ with interior lattice points.  Taking the facet normals of the Minkowski sum $\sum_{i=1}^s P_i$ produces a common matrix $A$ such that each $P_i$ can be written as $P_i=P_A(\mathbf b_i)$ with $\mathbf b_1,\dots, \mathbf b_s\in \S^{\geq d}(A)$ in the same type cone of $\S(A).$  Thus containment (\ref{eqn convex relation}) is an equality and $$P = \sum_{i=1}^s \alpha_i P_A(\mathbf b_i)=P_A\left(\sum_{i=1}^s\alpha_i\mathbf b_i\right),$$ 
so $\sum_{i=1}^s\alpha_i\mathbf b_i\in \S(A).$ Since $\S^{\geq d}(A)$ is convex relative to $\S(A)$ by Statement (i), we must have $ \sum_{i=1}^s\alpha_i\mathbf b_i \in \S^{\geq d}(A).$ Thus $P$ has interior lattice points and (ii) holds.

Now assume Statement (ii). Let $P_1,\dots, P_s$ be $d$-polytopes and $\mathbf v_1,\dots, \mathbf v_s\in \R^d$ such that each $P_i+\mathbf v_i$ is an integral polytope with interior lattice points.
Let $P=\sum_{i=1}^s \alpha_iP_i$ be a convex combination such that there exists $\mathbf v\in \R^n$ with $P+\mathbf v$ integral.  
For each $i\in[s],$ let $\mathbf w_i = (h_{P_i+\mathbf v_i}(-e_1),\dots, h_{P_i+\mathbf{v}_i}(-e_d))\in \R^d$, where $h_P(\mathbf u)=\max\limits_{\mathbf x\in P} \langle \mathbf x,\mathbf u\rangle$ is the \textit{support function} of $P$.
Since $P_i+\mathbf v_i$ is integral, $\mathbf w_i\in \Z^d$ and $P_i+\mathbf v_i+\mathbf w_i$ is an integral polytope supported by the hyperplanes $x_j\geq 0$ for all $j\in[d].$  
Now consider $$P'=\sum_{i=1}^s \alpha_i (P_i+\mathbf v_i+\mathbf w_i) = P+\sum_{i=1}^s \alpha_i(\mathbf v_i+\mathbf w_i),$$
which is a translate of the integral polytope $P+\mathbf v.$  Since the support function of a polytope is Minkowski-additive, $P'$ is also supported by the hyperplanes $x_j\geq 0$ for all $j\in[d].$  Therefore $P'$ is a translate of $P+\mathbf v$ by the vector $\mathbf w = (h_{P+\mathbf v}(-e_1),\dots, h_{P+\mathbf{v}}(-e_d))\in \Z^d$, so $P'$ is also integral. Since each $P_i+\mathbf v_i+\mathbf w_i$ contains interior lattice points, Statement (ii) implies $P'$ does as well, proving Statement (iii).  
Finally, Statement (iii) immediately implies Statement (ii), proving their equivalence.
\end{proof}

Additionally, Statement (ii) implies Statement (i) within each type cone of $\S(A)$.  In particular:

\begin{prop}\label{prop: conj converse direction}
Statement (ii) of Conjecture \ref{convex conj} implies that for any matrix $A,$ degree $k,$ and type cone $\C$ of the secondary fan of $A,$ $\S^{\geq k}(A)\cap \C$ is convex relative to $\S(A).$
\end{prop}
\begin{proof}
Let $\mathbf b=\sum_{i=1}^s \alpha_i\mathbf  b_i \in \S(A)$ be a convex combination of some  $\mathbf b_1,\dots, \mathbf b_s\in \S^{\geq k}(A)\cap \C$.  Then each $P_i:=P_A(\mathbf b_i)$ is integral of degree at least $k,$ so $(d-k+1)P_i$ contains interior lattice points for all $i\in[s].$  Since $\mathbf b\in \S(A)$ and all $\mathbf b_i$ are in the same type cone,
$P:=P_A(\mathbf b)=\sum_{i=1}^s \alpha_iP_i$ is integral. Therefore $$(d-k+1)P=\sum_{i=1}^s \alpha_i(d-k+1)P_i$$ is also integral.
By Statement (ii), $(d-k+1)P$ must also contain an interior lattice point, so $\deg(P)\geq k$ and $\mathbf b\in \S^{\geq k}(A)\cap \C.$
\end{proof}

In the next three sections, we prove parts of Conjecture \ref{convex conj} for polytopes of dimension 2 and dimension 3, as well as for those defined by unimodular matrices.  

\section{The 2-dimensional case}\label{sec: 2d case}

We first prove Conjecture \ref{convex conj} (ii) for 2-dimensional polytopes using a well-known classification of hollow polygons, which also implies Statements (i,iii) by Propositions \ref{prop: conj equiv} and \ref{prop: conj converse direction}.
A 2-dimensional integral polytope $P$ is hollow if and only if $P$ is either a Cayley polytope, defined below, or is lattice equivalent to the twice-dilated standard 2-simplex $2\Delta_2=\conv\{(0,0),(2,0),(0,2)\}$ (e.g. \cite{BatyrevNill06}).  

\begin{defin}
A $d$-polytope $P$ is a \textbf{Cayley polytope} if for some $0\neq \mathbf u \in \Z^n,$
$$w(P, \mathbf u):=\max_{\mathbf x\in P}\langle  \mathbf u,\mathbf x\rangle-\min_{\mathbf x\in P}\langle  \mathbf u,\mathbf x\rangle = 1,$$ i.e. $P$ lies between two parallel hyperplanes with lattice distance 1. 
\end{defin}

\begin{thm}\label{thm: 2d convexity}
The set of integral polygons with interior lattice points is convex relative to the set of all integral polygons.
\end{thm}

\begin{proof}
Let $P_1,\dots,P_s$ be integral polygons containing interior lattice points and  let $P = \sum_{i=1}^s \alpha_i P_i$ be any convex combination that is also integral.
Suppose for the sake of contradiction that $P$ is hollow.  Then $P$ is either a Cayley polytope or is lattice equivalent to $2\Delta_2$. 

First suppose $P$ is a Cayley polytope, i.e.  $w(P,\mathbf u)=1$ for some $0\neq \mathbf u\in \Z^n.$
Since polytope width in a fixed direction is Minkowski-additive, $$w(P,\mathbf u)=\sum_{i=1}^s \alpha_iw(P_i,\mathbf u) = 1.$$ Since each $P_i$ is integral, each width $w(P_i,\mathbf u)$ is a positive integer, so each must equal 1.  Therefore each $P_i$ is also a Cayley polytope
with no interior lattice points, a contradiction.

Now suppose $P$ is lattice equivalent to $2\Delta_2.$  Since simplices are indecomposable, each $P_i$ must be of the form $P_i=c_iP+\mathbf v_i$ for some $c_i>0$ and $\mathbf v_i\in \Z^2,$ so $$P= \sum_{i=1}^s \alpha_i(c_iP+\mathbf v_i) = \left(\sum_{i=1}^s \alpha_i c_i\right)P + \sum_{i=1}^s \alpha_i \mathbf v_i.$$ Thus $\sum_{i=1}^s \alpha_i c_i=1,$ so some $c_i\leq 1.$ Then either $P_i\cong \Delta_2$ or $P_i\cong 2\Delta_2$, a contradiction.
\end{proof}

\begin{cor}
Conjecture \ref{convex conj} holds in dimension 2.
\end{cor}
\begin{proof}
Statement (ii) is proven in Theorem \ref{thm: 2d convexity}, and Statement (iii) is implied by Proposition \ref{prop: conj equiv}.  For any matrix $A\in \Z^{n\times 2},$ there is only one maximal combinatorial type of polygon of the form $P_A(\mathbf b).$ Therefore $\S(A)$ is contained in one type cone, so Conjecture \ref{convex conj} (i) is implied by Proposition \ref{prop: conj converse direction}.
\end{proof}

\section{The 3-dimensional case}\label{sec: 3d case}

There is also a known classification of 3-dimensional hollow polytopes by Averkov, Wagner, and Weismantel \cite{maximal_hollow_3dim}.   Similarly to Section \ref{sec: 2d case}, we can use this classification to prove the contrapositive of Conjecture \ref{convex conj} (ii) in dimension 3. In particular, we assume $P=\sum_{i=1}^s \alpha_i P_i$ is an integral, hollow convex combination of some integral polytopes $P_1,\dots, P_s$. We then use a mixture of theoretical reductions and computational checks to verify that in any case, some $P_i$ must also be hollow.  This proves the following result.

\begin{thm}\label{thm: 3d convexity}
The set of 3-dimensional integral polytopes with interior lattice points is convex relative to the set of all 3-dimensional integral polytopes.    
\end{thm}

We now give the classification of 3-dimensional hollow polytopes from \cite{maximal_hollow_3dim}. Here, a \textbf{lattice projection} is an affine-linear map $\pi:\R^d\to \R^{d'}$ that induces a surjective lattice map $\pi:\Z^d\to \Z^{d'}.$

\begin{thm}[\cite{maximal_hollow_3dim}]\label{thm: 3d maximal hollow} Let $P$ be a 3-dimensional hollow polytope.  Then either $P$ is a Cayley polytope, $P$ admits a lattice projection to 2$\Delta_2$, or 
up to a unimodular transformation, $P$ is contained in one of the following polytopes:
\begin{itemize}
    \item The simplex $M_1=\conv(\{0, 2e_1,3e_2,6e_3\})$
    \item The simplex $M_2=\conv(\{0,2e_1,4e_2,4e_3\})$
    \item The simplex $M_3=\conv(\{0,3e_1,3e_2,3e_3\})$
    \item The simplex $M_4=\conv(\{0,e_1,2e_1+4e_2,3e_1+4e_3\})$
    \item The simplex $M_5=\conv(\{0,e_1,2e_1+5e_2,3e_1+5e_3\})$
    \item The simplex $M_6=\conv(\{0,3e_1,e_1+3e_2,2e_1+3e_3\})$
    \item The simplex $M_7=\conv(\{0,4e_1,e_1+2e_2,2e_1+4e_3\})$
    \item The pyramid $M_8=\conv(B\cup \{a\})$, where $B=\conv(\{\pm 2e_1,\pm 2e_2\})$ and $a=(1,1,2)$
    \item The pyramid $M_9=\conv(B\cup \{a\})$, where $B=\conv(\{-e_1,-e_2,2e_1,2e_2\})$ and $a=(1,1,3)$
    \item The prism $M_{10}=\conv(B\cup (B+u)),$ where $B=\conv(\{e_1,e_2,-(e_1+e_2)\})$ and $u=(1,2,3)$
    \item The prism $M_{11}=\conv(B\cup (B+u)),$ where $B=\conv(\{\pm e_1, 2e_2\})$ and $u=(1,0,2)$
    \item The parallelepiped $M_{12}=\conv(\{\sigma_1u_1+\sigma_2u_2+\sigma_3u_3\mid \sigma_1,\sigma_2,\sigma_3\in\{0,1\}\}),$ where $u_1=(-1,1,0),$ $u_2=(1,1,0),$ and $u_3=(1,1,2).$
\end{itemize}
\end{thm}

Recall that we will assume $P=\sum_{i=1}^s\alpha_iP_i$ is hollow and want to show that some $P_i$ must be hollow as well.  The following ``Filter Lemma" proves this is true for a large subset of the hollow polytopes in the classification above, reducing the possibilities for $P$ to a finite set of polytopes up to a unimodular transformation. 

\begin{lem}[Filter Lemma] \label{lem: 3d reduction}
Let $P$ be a hollow 3-dimensional integral polytope.  If $P=\sum_{i=1}^s \alpha_i P_i$ for some integral polytopes $P_1,\dots, P_s$, then some $P_i$ must also be hollow if one of the following holds:
\begin{itemize}
    \item[(a)] $P$ is a Cayley polytope, 
    \item[(b)] $P$ admits a lattice projection to $2\Delta_2$,
    \item[(c)] the deformation cone of $P$ has dimension 4,  or
    \item[(c)] $P$ is contained in one of the simplices $M_1$, $M_2,$ or $M_3$ from Theorem \ref{thm: 3d maximal hollow}.
    
\end{itemize}
\end{lem}

\begin{proof}
\begin{itemize}
    
\item[(a)] This follows from the second paragraph of the proof of Theorem \ref{thm: 2d convexity}, which proves the same statement in the 2-dimensional case. 

\item[(b)] Suppose there exists a lattice projection $\pi:\R^3\to \R^2$ such that $\pi(P)=2\Delta_2.$  Since $\pi$ is an affine function, $$2\Delta_2=\pi(P)=\pi\left(\sum_{i=1}^s \alpha_i P_i\right)=\sum_{i=1}^s \alpha_i \pi(P_i).$$  By Theorem \ref{thm: 2d convexity}, some $\pi(P_i)$ must be hollow, so $P_i$ is hollow as well.

\item[(c)] For a given polytope $P=P_A(\mathbf b)$, the deformation cone of $P$ contains all vectors $\mathbf b'$ such that the normal fan of $P_A(\mathbf b')$ is the same as or coarsens that of $P.$  For a 3-dimensional polytope $P,$ this cone always contains a 3-dimensional lineality space representing translations of $P.$  It also always contains a ray outside of the translation space, representing dilations of the polytope, and thus the deformation cone is always of dimension at least 4.  If the cone is exactly 4-dimensional, then every deformation $P'$ of $P$ is a homothetic copy of $P,$ i.e. $P'=cP+\mathbf v$ for some $c\geq 0$ and $\mathbf v\in \R^3.$  By the same proof as the $P\cong 2\Delta_2$ case of Theorem \ref{thm: 2d convexity}, this implies that some $P_i$ must also be hollow.

\item[(d)] Suppose $P\subset M_\ell$ with $\ell\in[3].$  Notice that $M_\ell$ is of the form
\begin{equation} \label{eqn M_i inequalities}
\begin{bmatrix}
    -1 & 0 & 0 \\ 0 & -1 & 0 \\ 0 & 0 & -1 \\
    m_{\ell1} & m_{\ell2} & m_{\ell3}
\end{bmatrix} \mathbf x \leq \begin{bmatrix}
    0 \\ 0 \\ 0 \\ b_\ell
\end{bmatrix}
\end{equation}
with $\mathbf m_\ell=(m_{\ell1},m_{\ell 2}, m_{\ell3})\in \Z^3$ and $b_\ell \in \Z.$
We now show that we may assume each $P_i$ has the same support function as $P$ in the directions of the first three hyperplanes in this representation of $M_\ell.$
Here, the \textit{support function} of $P$ in the direction $\mathbf v$ is defined as $h_P(\mathbf v):= \max\limits_{\mathbf x\in P} \langle \mathbf x, \mathbf v\rangle$.   Now define $$\mathbf h_P:=\big(h_P(-e_1),h_P(-e_2),h_P(-e_3)\big)\in \R^3.$$
For each $i\in[s],$ let $\mathbf w_i = \mathbf h_{P_i}-\mathbf h_{P}.$ 
Since $P$ and $P_i$ are integral, $\mathbf w_i\in \Z^3$, so $P_i':=P_i+\mathbf w_i$ is also integral.
Now, for each $j\in[3],$ $$h_{P_i'}(-e_j) = h_{P_i}(-e_j)+\langle \mathbf h_{P_i}-\mathbf h_P, -e_j\rangle = h_P(-e_j)\leq h_{M_\ell}(-e_j)= 0.$$
Since support functions are Minkowski-additive,
$$\sum_{i=1}^s \alpha_i P_i'
=\sum_{i=1}^s\alpha_iP_i+\sum_{i=1}^s\alpha_i \mathbf w_i
=P+\sum_{i=1}^s \alpha_i \mathbf h_{P_i} - \sum_{i=1}^s \alpha_i \mathbf h_{P} 
= P+\mathbf h_{\sum_{i=1}^s \alpha_iP_i} - \mathbf h_P =P.$$ 
Therefore $h_P(\mathbf m_\ell)\leq h_{M_\ell}(\mathbf m_\ell)=b_\ell$ implies  that 
$$h_{P}(\mathbf m_\ell)=h_{\sum_{i=1}^s \alpha_i P_i'}(\mathbf m_\ell)=\sum_{i=1}^s \alpha_i h_{P_i'}(\mathbf m_\ell)\leq b_i,$$ so some $P_i'$ satisfies $h_{P_i'}(\mathbf m_\ell)\leq b_i$, and hence satisfies all inequalities in (\ref{eqn M_i inequalities}).  Thus $P_i'\subset M_\ell$, so $P_i'$ is hollow and $P_i=P_i'-\mathbf w$ is as well. \qedhere 
\end{itemize}
\end{proof}

We now use these filters to reduce the set of possibilities for $P$ to a finite list up to unimodular transformation. 
In the following theorem, we describe a computational method to verify that all remaining cases of hollow polytopes $P=\sum_{i=1}^s \alpha_iP_i$ also imply that some $P_i$ is hollow.  The corresponding code in SageMath is available on Github \href{https://github.com/julietwhidden1/3-dimensional-lattice-point-convexity}{here} and  took approximately 6 minutes to run. 

We note that filter (b) is useful because polytopes $M_1,$ $M_2,$ and $M_3$ are the largest polytopes of the list, containing 23, 22, and 20 lattice points, respectively.  All others contain between 10 and 18 lattice points, making it computationally feasible to check every subpolytope of $M_4,\dots, M_{12}.$

\begin{proof}[Proof of Theorem~\ref{thm: 3d convexity}]
Let $P_1,\dots, P_s$ be 3-dimensional integral polytopes and let $P=\sum_{i=1}^s \alpha_i P_i$ be any convex combination that is integral and hollow.  We wish to show that some $P_i$ must also be hollow.

By Lemma \ref{lem: 3d reduction}, we are done if $P$ is a Cayley polytope, admits a lattice projection to $2\Delta_2,$ or is a subset of $M_1,$ $M_2,$ or $M_3$.  Therefore by Theorem \ref{thm: 3d maximal hollow}, we may assume that up to a unimodular transformation, $P$ is a subset of $M_\ell$ for some $\ell\in \{4,\dots, 12\}.$  Assume $UP+\mathbf v\subseteq M_\ell$ for some unimodular matrix $U$ and vector $\mathbf v\in \Z^3.$  Then 
$$UP+\mathbf v=U\left(\sum_{i=1}^s \alpha_iP_i\right)+\mathbf v = \sum_{i=1}^s \alpha_i \big(UP_i +\mathbf v\big)\subseteq M_\ell. $$ 
If some $UP_i+\mathbf v$ is hollow, then $P_i$ is as well.  Therefore we may use this decomposition instead and assume that $P\subseteq M_\ell.$
This reduces the possibilities for $P$ to the finite set of integral subpolytopes of $M_4,\dots, M_{12}$.  We verify computationally that all of these cases imply some $P_i$ is hollow using the following procedure in SageMath. 

We first brute-force iterate through each subset of the integral point sets of each of these polytopes to collect a list of possible candidates for $P.$  This simply uses the function \texttt{integral\_points} in the Polyhedron class and the built-in function \texttt{subsets}.
We then apply the following sequence of filters to remove the cases that are already proven by  Lemma \ref{lem: 3d reduction}.
\begin{itemize}

    \item We first use \texttt{filter\_a} to filter out the Cayley polytopes $P$ which lie between two hyperplanes of lattice distance one, each parallel to a facet of $P.$  This function computes $w(P,\mathbf u)=\max\limits_{\mathbf v}({\mathbf u\cdot \mathbf v})-\min\limits_{\mathbf v}({\mathbf u\cdot \mathbf v})$ over all vertices $\mathbf v$ of $P$ for each facet normal vector $\mathbf u,$ and eliminates $P$ if some $w(\mathbf u)=1.$ 
    \item We then use \texttt{filter\_b} to eliminate all polytopes that admit a coordinate projection to $2\Delta_2,$ which is easier to check than general lattice projections. This function simply computes each of the three coordinate projections of $P$ to $\R^2$ and checks if any projection is a twice-dilated unimodular simplex. 
    
    \item We finally use \texttt{filter\_c} to filter out all polytopes whose deformation cone has dimension 4 using Sage's built-in function \texttt{deformation\_cone} in the Polyhedron class.  
    
\end{itemize}
After these three filters, only 53 candidates for $P$ remain.  We check the remaining cases by computing each polytope's deformation cone and limiting the search space of possible summands $P_i$.  The following function \texttt{reduced\_def\_polytope} outputs a lower-dimensional bounded subset of the deformation cone, which we show is still guaranteed to contain a translate of some $P_i.$

Using similar ideas to Lemma \ref{lem: 3d reduction} (c), we may decompose $P=\sum_{i=1}^s\alpha_iP_i',$ where each $P_i'$ is a translate of $P_i$ that shares a fixed vertex in common with $P$.  Specifically, write $P=P_A(\mathbf b)$ and $P_i=P_A(\mathbf b_i)$ for each $i\in[s],$ and let $A_3\in \Z^{3\times 3}$ consist of three linearly independent rows $\mathbf a_1, \mathbf a_2,\mathbf a_3$ of $A$ corresponding to facets of $P$ containing some fixed vertex $\mathbf v.$ Then let $$P_i'=P_i+A_3^{-1}\begin{pmatrix}
h_P(\mathbf a_1)-h_{P_i}(\mathbf a_1)\\
h_P(\mathbf a_2)-h_{P_i}(\mathbf a_2)\\
h_P(\mathbf a_3)-h_{P_i}(\mathbf a_3)
\end{pmatrix} = P_A\left(\mathbf b_i+AA_3^{-1}\begin{pmatrix}
h_P(\mathbf a_1)-h_{P_i}(\mathbf a_1)\\
h_P(\mathbf a_2)-h_{P_i}(\mathbf a_2)\\
h_P(\mathbf a_3)-h_{P_i}(\mathbf a_3)
\end{pmatrix}\right).$$  Now, $h_{P_i'}(\mathbf a_i)=h_P(\mathbf a_i)$ for all $i\in[s]$ and $j\in[3],$ and again we have $P=\sum_{i=1}^s\alpha_iP_i'.$

Therefore we can restrict to decompositions of this form and quotient out by the translation space of the deformation cone of $P$ by fixing the corresponding values $b_1,b_2,b_3$. This decreases the deformation cone's dimension by three and results in a cone $C_1$ with one vertex $\mathbf p$, representing the unique 0-dimensional polytope up to translation, and a 0-dimensional lineality space.  

Let $\mathbf b_i'\in C_1$ such that $P_i'=P_A(\mathbf b_i')$. Since $C_1$ is contained in one type cone of the secondary fan of $A$, we have $\mathbf b=\sum_{i=1}^s\alpha_i\mathbf b_i'.$  
We now use the observation that for any hyperplane in $\R^n$ given by $\mathbf a \mathbf x = c$ and containing the vector $\mathbf b,$ there must exist some $i\in[s]$ such that $\mathbf a \mathbf b_i'\leq c$ and some $j\in[s]$ such that $\mathbf a \mathbf b_j'\geq c.$  The function \texttt{reduced\_def\_polytope} chooses the hyperplane containing $P$ whose facet normal is $\mathbf b-\mathbf p$ and intersects $C_1$ with the half-space equal to the side of this hyperplane that contains $\mathbf p.$

For arbitrary polytopes $P,$ the resulting polyhedron need not be bounded, but for each of the 53 remaining polytopes, this function returns a bounded polytope $C_2.$  By construction, $C_2$ must contain some $\mathbf b_i'$.  Recall that each $\mathbf b_i$ is integral, so 
$$\mathbf b_i'=\mathbf b_i+AA_3^{-1}\begin{pmatrix}
h_P(\mathbf a_1)-h_{P_i}(\mathbf a_1)\\
h_P(\mathbf a_2)-h_{P_i}(\mathbf a_2)\\
h_P(\mathbf a_3)-h_{P_i}(\mathbf a_3)
\end{pmatrix}\in \frac{1}{\det(A_3)}\Z^n.$$
Finally, the function \texttt{all\_polytopes\_hollow} iterates through the finitely many points in $C_2\cap \frac{1}{\det(A_3)}\Z^n$ and checks if each corresponding polytope that is integral up to translation is also hollow.  This function returns True for each of the 53 polytopes, showing that each decomposition of a hollow polytope $P$ has some hollow summand $P_i$. This computationally verifies the desired result. 
\end{proof}

Again by Proposition \ref{prop: conj equiv}, this implies Conjecture \ref{convex conj} (iii) as well.  It does not, however, directly imply Statement (i), since matrices $A\in \Z^{n\times 3}$ can define multiple maximal combinatorial types of polytopes of the form $P_A(\mathbf b).$

For dimensions $d\geq 4,$ there is no known complete classification of hollow polytopes, so one would need a new proof strategy to generalize Theorem \ref{thm: 3d convexity} to higher dimensions.

\section{The unimodular case}\label{sec: unimodular case}

In the special case that $A$ is unimodular, we prove Conjecture \ref{convex conj} (i) and show that polytopes with interior lattice points satisfy a stronger version of convexity as well.

We say an integral matrix $A$ of rank $r$ is \textbf{unimodular} if for every set of $r$ linearly independent rows of $A$, the GCD of the determinants of its maximal minors is 1 \cite{schrijver}.  For full column rank matrices that define polytopes, this is equivalent to the property that every maximal minor has determinant 0, 1 or $-1$.
We also have the following equivalence, partly due to Hoffman and Kruskal \cite{hoffman1956integral}.

\begin{thm}\label{thm: unimodular equivalence}
For any matrix $A\in \Z^{n\times d}$ whose set of rows
is centrally symmetric, the following are equivalent:
\begin{itemize}
    \item[(i)] $A$ is unimodular,
    \item[(ii)] for each integral vector $\mathbf b\in \Z^n,$ the polyhedron $P_A(\mathbf b)$ is integral,
    \item[(iii)] for every $\mathbf x\in \R^d,$ there exists some $\mathbf y\in \Z^d$ such that $|A(\mathbf y-\mathbf x)|<\mathbf 1.$ 
\end{itemize}
\end{thm}

\begin{proof}
Conditions (i) and (ii) are equivalent by Hoffman and Kruskal (\cite{hoffman1956integral}; Theorem 21.5, \cite{schrijver}).  
Assume (ii) holds. 
Let $\mathbf x\in \R^d$ and define $Q = P_A(\lceil A\mathbf x\rceil),$ where the ceiling is taken coordinate-wise.  
Then $Q$ is integral by (ii) and is nonempty, as $\mathbf x\in Q$.  
Therefore there exists some integral $\mathbf y\in Q\cap \Z^d$ satisfying $A\mathbf y\leq \lceil A\mathbf x\rceil,$ so $$A(\mathbf y-\mathbf x) = A\mathbf y-A\mathbf x \leq \lceil A\mathbf x\rceil - A\mathbf x < (A\mathbf x+\mathbf 1)-A\mathbf x = \mathbf 1.$$ 
For each row $A_i$ of $A,$ $-A_i$ is also a row of $A$ by assumption, so $-A_i(\mathbf y-\mathbf x)< 1$ implies $A_i(\mathbf y-\mathbf x)>-1$ for all $i\in[n].$  Thus  $|A(\mathbf y - \mathbf x)|<\mathbf 1$ and Condition (iii) holds.

Now assume Condition (iii) and suppose for contradiction that there exists some $\mathbf b\in \Z^n$ such that $P_A(\mathbf b)$ is not integral.  Then there is some vertex $\mathbf v\in P_A(\mathbf b)\backslash \Z^d$. Partition the rows of $A$ and $\mathbf b$ into $ A=\begin{pmatrix}
    A_1 \\A_2
\end{pmatrix}$ and $\mathbf b = \begin{pmatrix}
    \mathbf b_1 \\\mathbf b_2
\end{pmatrix}$ such that $A_1\mathbf v = \mathbf b_1$ and $A_2 \mathbf v < \mathbf b_2.$  By (iii), there exists $\mathbf w\in \Z^d$ such that $$|A(\mathbf w - \mathbf v)| = \left|\begin{pmatrix}
    A_1\mathbf w - \mathbf b_1 \\A_2\mathbf w - A_2 \mathbf v
\end{pmatrix}\right| <\mathbf 1.$$  Since $A_1$, $\mathbf w$, and $\mathbf b_1$ are all integral, $|A_1\mathbf w - \mathbf b_1|<1$ implies $A_1\mathbf w - \mathbf b_1=0,$ so  $A_1\mathbf w = \mathbf b_1$.  Since $A_1$ consists of all inequalities that are tight at vertex $\mathbf v,$ $A_1$ must have rank $d,$ so $\mathbf v$ is the unique solution to $A_1\mathbf x = \mathbf b_1.$  Thus $\mathbf w = \mathbf v,$ contradicting $\mathbf v\not\in \Z^d.$
\end{proof}

This result simplifies the description of $\S^{\geq k}(A)$ in Theorem \ref{thm: deg >= k set} to the set of integral points in a translated polyhedral cone, implying Conjecture \ref{convex conj} (i) in the case that $A$ is unimodular.

\begin{thm} \label{thm: deg >= k set unimodular}
Fix a unimodular matrix $A\in \Z^{n\times d}$ and degree $k\in\{0,\dots,d\}$.  Then $\S^{\geq k}(A)$ is convex relative to $\S(A)$ and given by $$ \S^{\geq k}(A)= \S(A)\cap \frac{1}{d-k+1}\Big(\F(A)+\mathbf 1\Big).$$
\end{thm}
\begin{proof}
Let $k'=d-k+1$.  By Theorem \ref{thm: unimodular equivalence}, $\F(A)\cap \Z^n = \F_\Z(A) \cap \Z^n,$ as every $P_A(\mathbf b)$ with $\mathbf b\in \Z^n$ is integral. 
This also implies that $\F(A)\cap k'\Z^n = \F_\Z(A) \cap k'\Z^n$.  
Thus  $$\Z^n\cap \frac{1}{k'}\big(\F_\Z(A)+\mathbf 1)= \frac{1}{k'}\Big(\big(\F_\Z(A)\cap k'\Z^n\big)+\mathbf 1\Big)=\frac{1}{k'}\Big(\big(\F(A)\cap k'\Z^n\big)+\mathbf 1\Big)=\Z^n \cap \frac{1}{k'}\big(\F(A)+\mathbf 1\big).$$ 
Applying this to Theorem \ref{thm: deg >= k set} and using $\S(A)\subseteq \Z^n,$ we have 
$$\S^{\geq k}(A)=\S(A) \cap  \frac{1}{k'}\Big(\F_\Z(A)+\mathbf 1\Big) = \S(A) \cap \frac{1}{k'}\Big(\F(A)+\mathbf 1\Big).$$ 
The set $\F(A)$ is convex, as seen in Proposition \ref{prop: feasibility cones}.  Since $A$ is unimodular, $\S(A)$ is equal to the set of integral points in the secondary fan given by $A,$ which is a convex polyhedral fan. 
Therefore $\S^{\geq k}(A)$ is equal to the set of integral points in a translated polyhedral cone, so is convex relative to $\S(A).$
\end{proof}

Since convex combinations of polytopes of the form $P_A(\mathbf b)$ can't always be written in the same form, Theorem \ref{thm: deg >= k set unimodular} cannot tell us about all convex combinations of polytopes of this form.  
Using property (iii) of Theorem \ref{thm: unimodular equivalence}, we have the following strengthening, which also no longer requires convex combinations to be integral.

\begin{thm} \label{thm: unimodular combinations}
Let $A\in \Z^{n\times d}$ be unimodular. Any convex combination of integral polytopes of the form $P_A(\mathbf b)$ containing interior lattice points also contains an interior lattice point.
\end{thm}

\begin{proof}  
Since $\begin{bmatrix}
A \\ -A
\end{bmatrix}$ is unimodular and does not restrict the set of polytopes we can define, we may assume that $A$ is already of this form and the set of rows of $A$ is centrally symmetric. 
Let $P_1=P_A(\mathbf b_1),\dots, P_s = P_A(\mathbf b_s)$ be integral polytopes that each contain an interior lattice point $\mathbf p_i\in P_i^\circ\cap \Z^d$. 
Let $$P = \sum_{i=1}^s \alpha_i P_i, \qquad \quad  \mathbf p = \sum_{i=1}^s \alpha_i \mathbf p_i$$ for some $0\leq \alpha_i\leq 1$ with $\sum_{i=1}^s \alpha_i=1.$  Then $\mathbf p\in P^\circ$, but $\mathbf p$ is not necessarily integral. By Theorem \ref{thm: unimodular equivalence}, there exists $\mathbf q\in \Z^d$ such that $|A(\mathbf q - \mathbf p)|< \mathbf 1.$  Let $\boldsymbol \delta = \mathbf q - \mathbf p$.
Since $\mathbf p_i\in P_i^\circ$, $A \mathbf p_i <\mathbf b_i,$ which implies $A \mathbf p_i\leq \mathbf b_i-\mathbf 1,$  as each component is integral. 
Thus $$ A(\mathbf p_i+\boldsymbol\delta) = A \mathbf p_i+A\boldsymbol\delta <  (\mathbf b_i-\mathbf1)+\mathbf1 = \mathbf b_i,$$ so $\mathbf p_i+\boldsymbol\delta \in P_i^\circ$ for each $i\in[s].$ 
Finally, we have
\begin{equation*}
\mathbf q = \mathbf p+\boldsymbol\delta = \left(\sum_{i=1}^s \alpha_i \mathbf p_i\right) + \boldsymbol\delta = \sum_{i=1}^s \alpha_i(\mathbf p_i+\boldsymbol\delta) \in \sum_{i=1}^s \alpha_i P_i^\circ = P^\circ, 
\end{equation*}
so $\mathbf q$ is an interior lattice point of $P.$
\end{proof}

We note that this proves a stronger statement in the unimodular case than conjectured in Conjecture \ref{convex conj}---it proves that \textit{any} convex combination of these polytopes also contains interior lattice points, not just the integral ones.
The following example shows that this generalization is false in the non-unimodular case.

\begin{ex} \label{ex: non-integral non-unimodular}
Define $P_1 := P_A(\mathbf b_1)$, $P_2:=P_A(\mathbf b_2),$ and $P:=\frac{2}{3}P_1+\frac{1}{3}P_2 = P_A(\mathbf b)$ for
$$A = \begin{pmatrix}
0 & 1 \\ 2 & 3 \\ -3 & -1
\end{pmatrix}, \; \mathbf b_1 = \begin{pmatrix}
0 \\ 6 \\ -3
\end{pmatrix},\; \mathbf b_2 = \begin{pmatrix}
    0 \\ 18 \\ -15 
\end{pmatrix}, \text{ and } \mathbf b = \frac{2}{3}\mathbf b_1+\frac{1}{3}\mathbf b_2 = \begin{pmatrix}
    0 \\ 10 \\
    -7 
\end{pmatrix},$$ 
shown in Figure \ref{fig: non-unimodular ex}. 
Here, $P_1$ and $P_2$ are both integral polytopes with interior lattice points, while $P$ is a non-integral convex combination of them without interior lattice points.
\begin{figure}[h]
    \centering
    \includegraphics[width=0.55\linewidth]{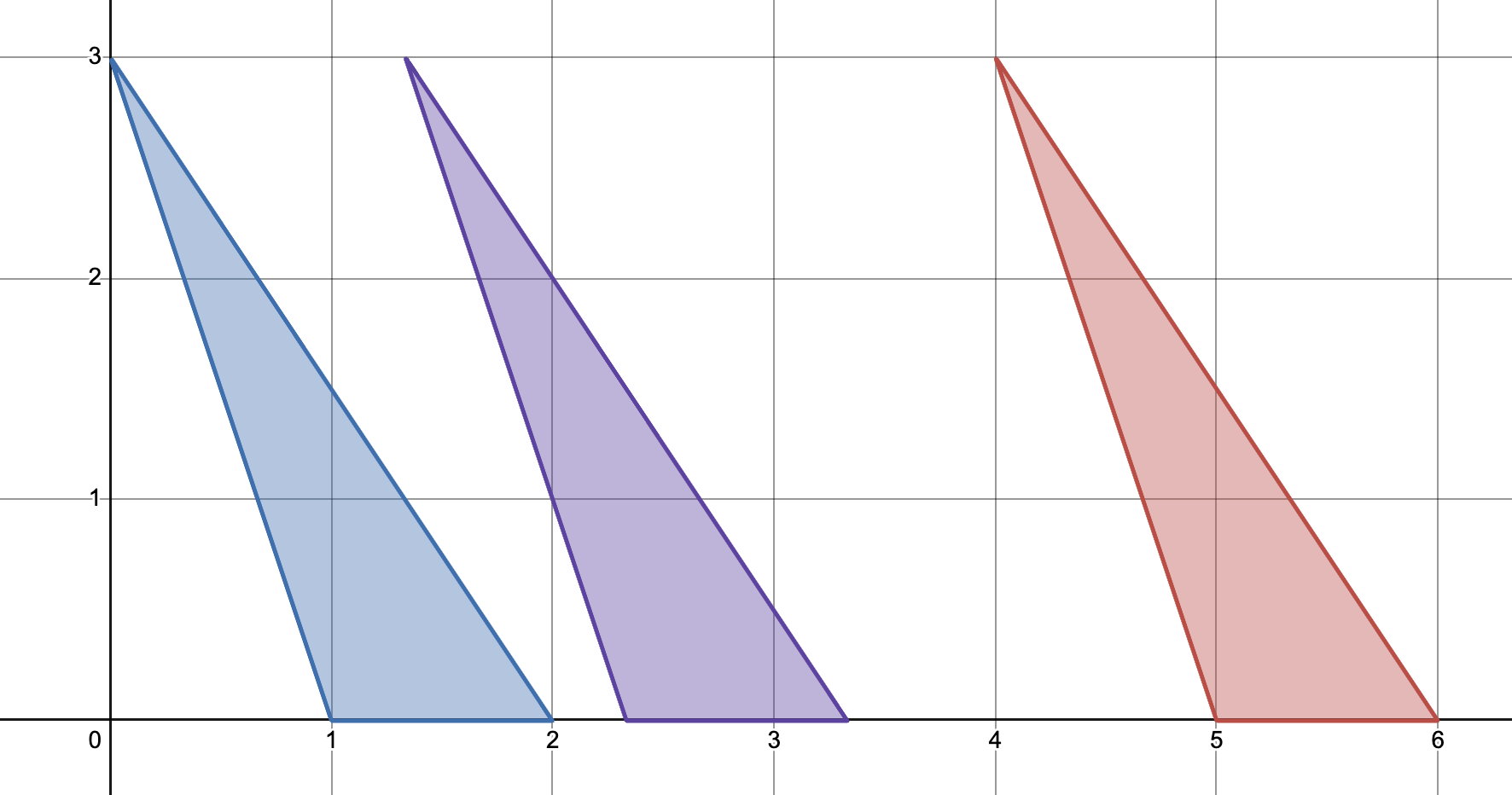}
    \caption{$P_1$ (blue), $P_2$ (red), and the convex combination $P$ (purple) from Example \ref{ex: non-integral non-unimodular}}
    \label{fig: non-unimodular ex}
\end{figure}

Therefore Theorem \ref{thm: unimodular combinations} is false for non-unimodular matrices in general, so it is necessary to restrict to relative convexity in Conjecture \ref{convex conj}.
\end{ex}

\section{Alcoved polytopes} \label{sec: alcoved}

In this section we explicitly characterize the degrees of all (type $A$) alcoved polytopes, both algebraically in the support cone, and geometrically in terms of coordinate projections to simplices.  
We also provide a running example of the degree regions of 2-dimensional alcoved polytopes. 

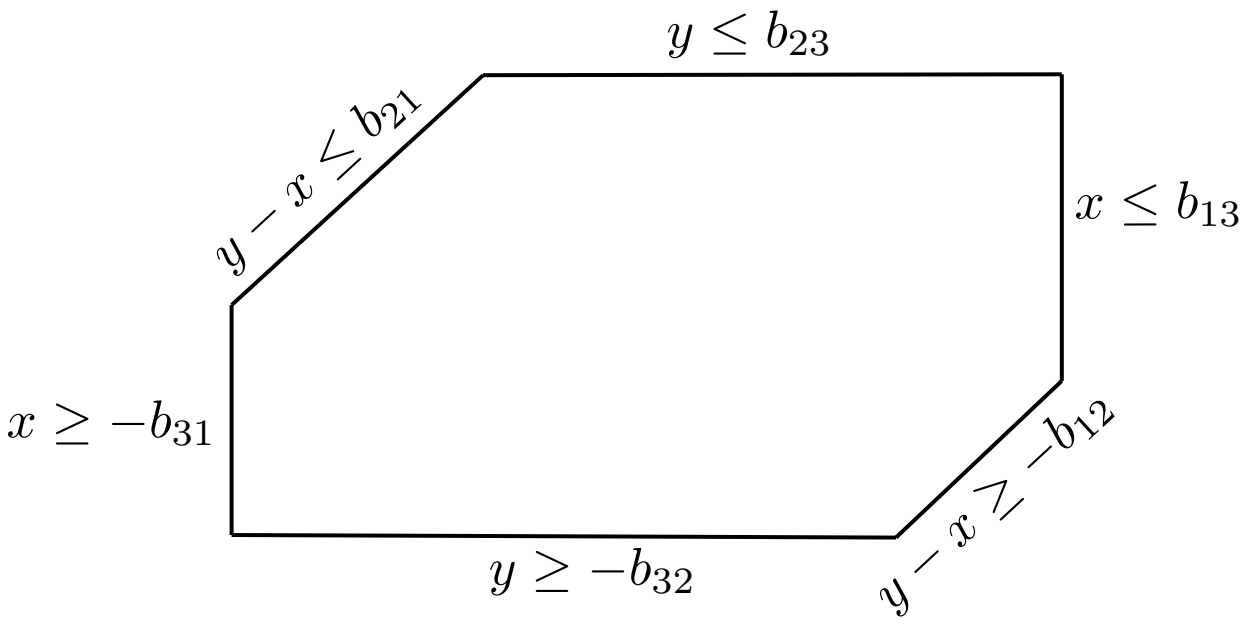
\begin{figure}[h]

\centering
\tikzset{every picture/.style={line width=0.75pt}} 

\begin{tikzpicture}[x=0.75pt,y=0.75pt,yscale=-1,xscale=1]
\draw    (130,170.99) -- (130,228.69) ;
\draw    (130,170.99) -- (193.12,113.3) ;
\draw    (193.12,113.3) -- (338.33,113.08) ;
\draw    (338.33,113.08) -- (338.33,190.01) ;
\draw    (296.71,229.33) -- (338.33,190.01) ;
\draw    (130,228.69) -- (296.71,229.33) ;
\draw (237.59,95.56) node [anchor=north west][inner sep=0.75pt]    {$y\leq b_{23}$};
\draw (120.73,155.74) node [anchor=north west][inner sep=0.75pt]  [rotate=-317.4]  {$y-x\leq b_{21}$};
\draw (339.96,138.52) node [anchor=north west][inner sep=0.75pt]  [rotate=-359.76]  {$x\leq b_{13}$};
\draw (287.12,241.24) node [anchor=north west][inner sep=0.75pt]  [rotate=-317.21]  {$y-x\geq -b_{12}$};
\draw (193,230.4) node [anchor=north west][inner sep=0.75pt]    {$y\geq -b_{32}$};
\draw (72,193.4) node [anchor=north west][inner sep=0.75pt]    {$x\geq -b_{31}$};
\end{tikzpicture}

\caption{A general 2-dimensional alcoved polytope}
\label{fig: 2d alcoved}

\end{figure}

A $d$-dimensional \textbf{alcoved polytope} is a polytope of the form $$P(\mathbf b)=\{\mathbf x\in \R^d\mid  x_i-x_j\leq b_{ij} \text{ for all distinct } i,j\in[d+1], \text{ where } x_{d+1}=0\}$$ for some $\mathbf b=(b_{ij})_{i\neq j\in[d+1]}\in \R^{d(d+1)}.$ 
For each dimension $d,$ there is a corresponding alcoved matrix $A_d \in \Z^{d(d+1)\times d}$ whose rows are obtained by deleting the last coordinate from the vectors $e_i-e_j\in \R^{d+1}$ for distinct $i,j\in [d+1]$. Thus we leave off the matrix $A$ in the notation $P(\mathbf b)$ in this section. It is well-known that the matrix $A_d$ is unimodular and that its support cone, commonly called the \textbf{metric cone} or \textbf{alcoved cone}, is given by 
$$\S(A_d)=\{\mathbf b\in \Z^{d(d+1)}\mid  b_{ij}+b_{jk}\geq b_{ik} \text{ for all distinct } i,j,k\in [d+1]\}.$$
There is one maximal type of 2-dimensional alcoved polytope, shown in Figure \ref{fig: 2d alcoved}.
For dimensions $d\geq 3,$ there are many different combinatorial types of alcoved polytopes, whose sums are not in general alcoved \cite{alcoved_polytopes_add}. 

To apply Theorem \ref{thm: unimodular combinations} and study the degree regions of $d$-dimensional alcoved polytopes, we also need the feasibility cone of $A_d$, given below.

\begin{prop}\label{prop: alcoved support cone}
The feasibility cone of $d$-dimensional alcoved polytopes is given by  $$\F(A_d) = \{\mathbf b\in \R^{d(d+1)}\mid  b_{i_1i_2}+b_{i_2i_3}+\cdots + b_{i_{\ell-1}i_\ell} + b_{i_\ell i_1}\geq 0 \text{ for all distinct } i_1,\dots, i_\ell\in [d+1]\}.$$   

\begin{proof}

Let $\mathbf b \in \F(A_d).$ Then  $P(\mathbf b)\neq \emptyset,$ so there exists some $\mathbf x\in P(\mathbf b)$ satisfying 
\begin{align*}
x_{i_1}-x_{i_2}&\leq b_{i_1i_2}\\ 
& \;\;\vdots \\
x_{i_{\ell-1}}-x_{i_\ell}&\leq b_{i_{\ell-1}i_\ell}\\
x_{i_\ell}-x_{i_1}&\leq b_{i_\ell i_1}
\end{align*}
for any choice of distinct $i_1,\dots, i_\ell\in [d+1].$  Adding these $\ell$ inequalities together gives \begin{equation}\label{alcoved lemma ieq}
0\leq b_{i_1i_2}+b_{i_2i_3}+\cdots + b_{i_{\ell-1}i_\ell} + b_{i_\ell i_1}.
\end{equation}
Now suppose $\mathbf b\in \R^{d(d+1)}$ satisfies Inequality (\ref{alcoved lemma ieq}) for all  distinct $i_1,\dots, i_\ell\in [d+1].$  Let $G(\mathbf b)$ be the complete weighted digraph on $d+1$ vertices such that each directed edge $ij$ has weight $b_{ij}$.  Define $\mathbf x\in \R^{d}$ such that $x_i$ is the minimum distance in $G(\mathbf b)$ from vertex $i$ to vertex $d+1$ for all $i\in[d].$  This distance is well-defined because (\ref{alcoved lemma ieq}) ensures $G(\mathbf b)$ has no negative cycles. By minimality,  $x_i\leq b_{ij}+x_j$ for all $i,j\in[d+1]$, so $x_i-x_j\leq b_{ij}$ and $\mathbf x\in P(\mathbf b).$  Therefore $P(\mathbf b)$ is nonempty and $\mathbf b$ is in the feasibility cone $\F(A_d)$. 
\end{proof}
\end{prop}

Since the matrix $A_d$ is unimodular, we can apply this description of $\F(A_d)$ to Theorem \ref{thm: deg >= k set unimodular} to characterize the degree of any integral alcoved polytope $P(\mathbf b)$ in terms of $\mathbf b.$

\begin{thm} \label{thm: alcoved degree formula}  For $\mathbf b\in \S(A_d)$ and $k\in\{0,\dots, d\},$ the alcoved polytope $P(\mathbf b)$ has degree at least $k$ if and only if for all distinct $i_1,\dots, i_\ell\in [d+1],$ 
$$b_{i_1i_2}+\dots+b_{i_{\ell-1}i_{\ell}}+b_{i_{\ell}i_1}\geq \frac{\ell}{d-k+1}.$$
\end{thm}

\begin{proof}
Let $\mathbf b\in \S(A_d)$ and set $k'=d-k+1.$ By Theorem \ref{thm: deg >= k set unimodular} and Proposition \ref{prop: alcoved support cone}, $P(\mathbf b)$ has degree at least $k$ if and only if 
\begin{align*}
\mathbf b\in \frac{1}{k'}\big(\F(A_d)+\mathbf 1\big) &\iff k'\mathbf b-\mathbf 1\in \F(A_d) \\
& \iff (k'b_{i_1i_2}-1)+\cdots + (k'b_{i_{\ell-1}i_\ell}-1) + (k'b_{i_\ell i_1}-1)\geq 0  \text{ for all distinct } i_1\dots,i_\ell\\
& \iff b_{i_1i_2}+\cdots + b_{i_{\ell-1}i_\ell}+ b_{i_\ell i_1} \geq \frac{\ell}{k'}\text{ for all distinct } i_1\dots,i_\ell. \qedhere
\end{align*}  
\end{proof}

\begin{rmk}
The degree $\geq k$ inequalities in Proposition 3.2 imply that the minimum normalized length of a directed cycle in the graph $G(\mathbf b),$ described in the proof of Proposition \ref{prop: alcoved support cone}, is at least $\displaystyle\frac{1}{d-k+1}.$  This minimum cycle mean is also equal to the unique \textit{tropical eigenvalue} $\lambda(M(\mathbf b))$ of the matrix $M(\mathbf b)\in \Z^{(d+1)\times (d+1)}$ defined by $M(\mathbf b)_{ii}=\infty$ and $M(\mathbf b)_{ij}=b_{ij}$ for $i\neq j$   \cite{tropical_geometry}.
Thus for any alcoved polytope $P(\mathbf b),$ $\deg(P(\mathbf b))\geq k$ if and only if $\displaystyle\lambda(M(\mathbf b))\geq \frac{1}{d-k+1}.$
\end{rmk}

We now use Theorem \ref{thm: alcoved degree formula} to examine the three degree regions of 2-dimensional alcoved polytopes.

\begin{ex}\label{alcoved ex 1}
The feasibility cone $\F(A_2)$ of 2-dimensional alcoved polytopes is given by 
\begin{align*}
\F(A_2)=\big\{\mathbf b \in \R^6 \mid  \;
 b_{12}+b_{21}\geq 0, \; b_{13}+b_{31}\geq 0, \; b_{23}+b_{32}\geq 0,\; 
 b_{12}+b_{23}+b_{31}\geq 0, \; b_{13}+b_{32}+b_{21}\geq 0\big\}.
\end{align*}
Polygons can have degree 0, 1, or 2, classified by Theorem \ref{thm: alcoved degree formula} as follows:

\begin{itemize}
    \item $\deg(P(\mathbf b))=2\iff  b_{ij}+b_{ji}\geq 2,\; b_{ij}+b_{jk}+b_{ki}\geq 3 \; \text{ for all distinct } i,j,k\in[3]$,
    \item $\deg(P(\mathbf b))\geq 1\iff  b_{ij}+b_{ji}\geq 1,\; b_{ij}+b_{jk}+b_{ki}\geq 2\; \text{ for all distinct } i,j,k\in[3]$,
    \item $\deg(P(\mathbf b))\geq 0\iff  b_{ij}+b_{ji}\geq 1,\; b_{ij}+b_{jk}+b_{ki}\geq 1\; \text{ for all distinct } i,j,k\in[3]$.
\end{itemize}

These regions form three nested polyhedral cones in $\R^6$, and intersecting each with $\S(A_2)$ yields the degree regions $\S^{\geq k}(A).$ 
To visualize them, we first quotient by the 2-dimensional translation space that shifts $\mathbf x \mapsto \mathbf x + \mathbf v$ and $b_{ij}\mapsto b_{ij}+v_i-v_j$ for some $\mathbf v\in \R^2$, which preserves degree.  
We do so by fixing $b_{31}=b_{32}=0.$  
We then slice the resulting 4-dimensional cone with the hyperplane $H_t$ given by  $$b_{12}+b_{13}+b_{21}+b_{23}+b_{31}+b_{32} = t.$$  
The value $b_{ij}+b_{ji}$ is equal to the lattice distance between the hyperplanes $x_i-x_j=b_{ij}$ and $x_j-x_i=b_{ji}$ supporting $P(\mathbf b)$, so this value of $t$ captures the sum of the widths of $P(\mathbf b)$ in these three alcoved directions.
There are finitely many alcoved polytopes with a given value of $t$ up to translation, so each slice is a 3-dimensional polytope.

Figure \ref{fig: 2d degree regions 2} shows these slices for $t=3,\dots,7$, colored by degree and illustrating the polytopes represented by each point of the cone. The region $\S^{2}(A_2)=\{\mathbf b\in \S(A_2)\mid  \deg(P(\mathbf b))=2\}$ is shown in red, $\S^{1}(A_2)$ in yellow, and $\S^{0}(A_2)$ in blue.  
We return to a geometric interpretation of these degree regions in Example \ref{ex: geometric alcoved}.

\begin{figure}[h]
    \centering
    \includegraphics[width=0.95\linewidth]{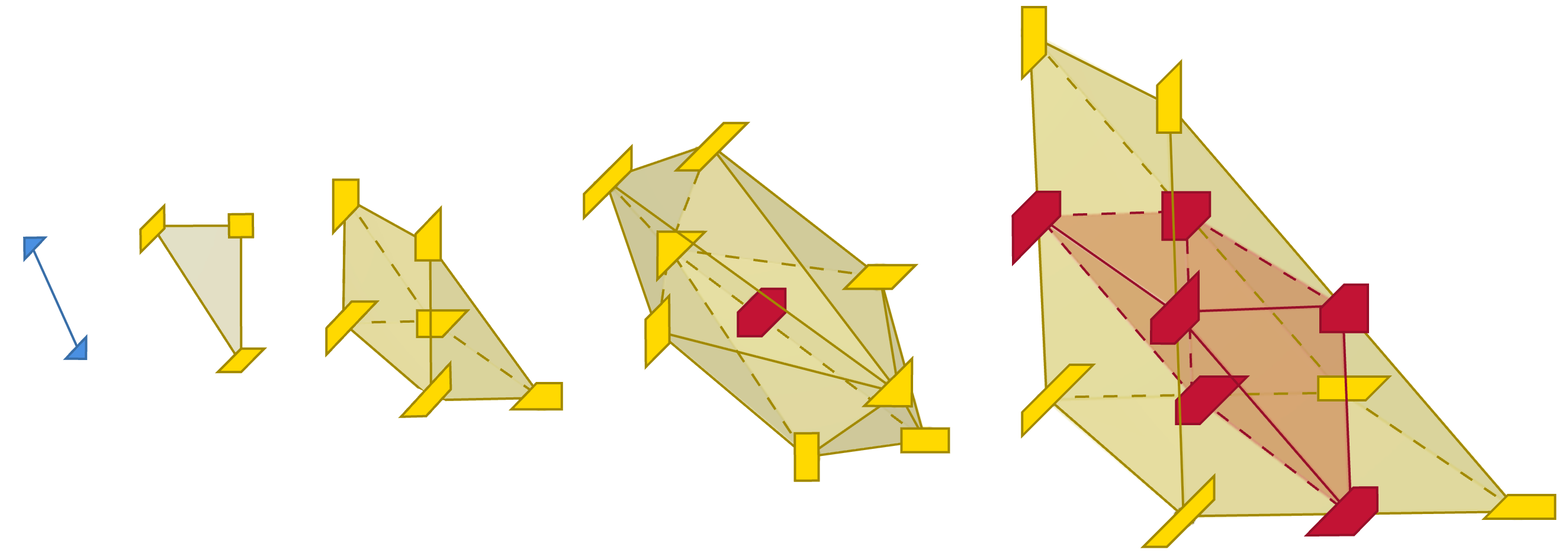}
    \caption{Slices of $\S(A_2)$ parameterized by $b_{12}=x,$ $b_{13}=y,$  $b_{21}=z,$  $b_{23}=t-x-y-z,$ and $b_{31},b_{32}=0$,  for $t=3,\dots, 7$ (from left to right).  
    The region $\S^{2}(A_2)$ is colored red,  $\S^{1}(A_2)$ yellow, and $\S^{0}(A_2)$ blue. Each integral point $\mathbf b$ is labeled with an image of $P(\mathbf b)$. }
    \label{fig: 2d degree regions 2}
\end{figure}

\end{ex}

Theorem \ref{thm: alcoved degree formula} algebraically computes alcoved polytope degrees.  We can also use a geometric interpretation of degree for another characterization based on simplices contained in our polytope.  We first show the degree of any dilated unimodular simplex. 

\begin{ex}\label{simplex ex}
Let $d\geq 2.$  Then $(d+1)\Delta_d$ is the smallest dilate of a unimodular $d$-simplex $\Delta_d$ that contains an interior lattice point, so $\codeg(\Delta_d)=d+1$ and $\deg(\Delta_d)=0.$  Similarly, for any $c\in\N,$ the codegree of the dilated simplex $c\Delta_d$ is $$ \codeg(c\Delta_d) = \min\{k\in \N \mid  ck\geq d+1\} = \left\lceil \frac{d+1}{c}\right\rceil,$$ so the degree of $c\Delta_d$ is $\deg(c\Delta_d)=d+1-\left\lceil \frac{d+1}{c}\right\rceil.$
\end{ex}

This allows us to bound the degree of any polytope that is contained in or admits a lattice projection to a simplex using the following proposition.  Recall that a \textbf{lattice projection} is an affine-linear map $\pi:\R^d\to \R^{d'}$ that induces a surjective lattice map $\pi:\Z^d\to \Z^{d'}.$

\begin{prop} Degree is monotone under the following two relations.
\begin{itemize}
    \item[(a)] If $P,Q$ are $d$-dimensional integral polytopes with $P\subseteq Q,$ then $\deg(P)\leq \deg(Q).$
    \item[(b)] If $P$ is a $d$-dimensional polytope that admits a lattice projection to a polytope $Q$ of dimension $d'\leq d,$ then $\deg(P)\leq \deg(Q)+d-d'.$
\end{itemize}
\end{prop}
\begin{proof}
(a) Let $k=\codeg(P).$ Then $\emptyset \neq (kP)^\circ \cap \Z^d\subseteq (kQ)^\circ \cap \Z^d$, so $\codeg(Q)\leq k.$  Degree and codegree are inversely related, so $\deg(P)\leq \deg(Q).$

(b) Suppose $\pi:\R^d\to \R^{d'}$ is a lattice projection with $\pi(P)=Q$, and let $k = \codeg(Q).$  Then $(k-1)Q$ is hollow and equal to $\pi\big((k-1)P\big)$ up to an integral translation, so $(k-1)P$ is also hollow (e.g. Corollary 1.3, \cite{nill2011projecting}).  Thus $\codeg(P)\geq k$ and 
$\deg(P) \leq \deg(Q)+d-d'.$
\end{proof}

Therefore the degree of any $d$-polytope $P$ is upper bounded by \begin{equation} \label{eqn: degree bound}
\deg(P)\leq \deg(c\Delta_{d'})+d-d' = d+1-\left\lceil \frac{d'+1}{c}\right\rceil  
\end{equation} for every $d',c\in \N$ such that $P$ is either contained in a copy of $c\Delta_{d'}$ or admits a lattice projection to a subset of $c\Delta_{d'}.$  In general, this gives an upper bound on $\deg(P)$ which need not be tight. For example, let $P = \conv(\{0,2e_1,2e_2,e_3\})\subset \R^3.$  Then $P$ has degree 1 but does not lattice project to $\Delta_2,$ which is the only simplex $c\Delta_{d'}$ where $d'\leq d$ and the right-hand side of (\ref{eqn: degree bound}) equals 1. 

For alcoved polytopes, however, this bound is exact and we need only check coordinate projections to simplices.  We say $P\twoheadrightarrow Q$ if $P$ admits a coordinate projection to a subset of $Q.$

\begin{thm} \label{thm: alcoved degree geometric}
    
Let $P$ be a $d$-dimensional alcoved polytope.  Then \begin{equation*} 
\deg(P)=\min\left(\big\{d\big\} \cup \left\{d+1-\left\lceil \frac{d'+1}{c}\right\rceil: c\leq d'\leq d \text{ and } P \twoheadrightarrow  c\Delta_{d'}\right\}\right).
\end{equation*}

\end{thm}

\begin{proof}

The upper bound was derived above with Inequality (\ref{eqn: degree bound}), since coordinate projections are lattice projections.  
For the lower bound, write $P=P(\mathbf b)$ for $\mathbf b\in \S(A_d)$ and let $k=\deg(P).$ Then $\mathbf  b$ does not satisfy the $\deg(P(\mathbf b))\geq k+1$ inequalities of Theorem \ref{thm: alcoved degree formula}, so there must be some cycle of distinct indices $i_1,i_2,\dots,i_\ell\in[d+1]$ such that \begin{align}
b_{i_1i_2}+ \dots + b_{i_{\ell-1}i_\ell}+b_{i_\ell i_1}<\frac{\ell}{d+1-(k+1)}=\frac{\ell}{d-k}. \label{ineq simplex}
\end{align}
Let $\pi:\R^d\to \R^{\ell-1}$ be the coordinate projection given by $\pi(\mathbf x)=(x_{i_1},\dots, x_{i_{\ell-1}}).$  Then $P':=\pi(P)$ is an $(\ell-1)$-dimensional alcoved polytope that still satisfies 
\begin{align*}
x_{i_1}-x_{i_2} & \leq b_{i_1i_2} \\
& \vdots \\
x_{i_{\ell-2}}-x_{i_{\ell-1}} & \leq b_{i_{\ell-2}i_{\ell-1}}  \\
x_{i_{\ell-1}} & \leq b_{i_{\ell-1}i_\ell}  \\
-x_{i_1} & \leq b_{i_\ell i_1}, 
\end{align*} 
which are precisely the $\ell$ inequalities defining a unimodular $(\ell-1)$-simplex $\Delta_{\ell-1}$, dilated by a factor of $m:=b_{i_1i_2}+ \dots + b_{i_\ell i_1}.$  Thus $P\twoheadrightarrow m\Delta_{\ell-1}.$ By Inequality (\ref{ineq simplex}), $\displaystyle m<\frac{\ell}{d-k},$ which rearranges to become 
$$k>d-\frac{\ell}{m}  \geq  d-\left\lceil \frac{\ell}{m}\right\rceil \quad \implies \quad k \geq d+1-\left\lceil \frac{\ell}{m}\right\rceil.$$ 
This value $\displaystyle d+1-\left\lceil \frac{\ell}{m}\right\rceil$ appears in the set being minimized in the theorem statement, since $P\twoheadrightarrow m\Delta_{\ell-1}$ and  $\displaystyle m<\frac{\ell}{d-k}\leq \ell$ implies $\displaystyle m\leq \ell-1\leq d.$ Therefore
\begin{align*}
& \deg(P)=k\geq d+1-\left\lceil \frac{\ell}{m}\right\rceil \geq \min\left(\big\{d\big\} \cup \left\{d+1-\left\lceil \frac{d'+1}{c}\right\rceil: c\leq d'\leq d \text{ and } P \twoheadrightarrow  c\Delta_{d'}\right\}\right). \qedhere
\end{align*}
\end{proof}

\begin{ex}\label{ex: geometric alcoved}  As seen in Example \ref{alcoved ex 1}, each 2-dimensional alcoved polytope with $\deg(P(\mathbf b))=0$ satisfies $$b_{12}+b_{23}+b_{31}=1 \qquad \text{or} \qquad b_{13}+b_{32}+b_{21}=1,$$ which both imply that $P(\mathbf b) \cong \Delta_2.$  There are only two such alcoved polytopes modulo translation, shown in blue in the $t=3$ slice of Figure \ref{fig: 2d degree regions 2}. 
Similarly, if $\deg(P(\mathbf b))=1,$ then either $$b_{ij}+b_{ji}=1 \qquad \text{or}  \qquad b_{ij}+b_{jk}+b_{ki}=2 $$ for some distinct $i,j,k\in[3].$  The first case implies $P(\mathbf b)\twoheadrightarrow \Delta_1$. All three polytopes in the $t=4$ slice of Figure \ref{fig: 2d degree regions 2} satisfy this, and there are six such polytopes in each slice $t\geq 5$.  Those in slices $t\geq 7$ are obtained by ``stretching'' one from slice $t-2$ while maintaining the projection to $\Delta_1.$
The second case implies $P(\mathbf b) \twoheadrightarrow 2 \Delta_2$, and there are only two such polytopes that are not also in the first case.  They are both copies of $2\Delta_2$ in the $t=6$ slice  of Figure \ref{fig: 2d degree regions 2}.  
\end{ex}

\section*{Acknowledgments}The author would like to thank Josephine Yu for helpful guidance, conversations, and edits on this paper. The author was partially supported by the Department of Education Graduate Assistance in Areas of National Need (GAANN) program at Georgia Tech (Award \#P200A240169). 

The background polytopes in Figure \ref{fig: 2d degree regions 2} were generated by SageMath with the help of ChatGPT (free model), which wrote code to plot these polytopes in our desired layout.  The smaller polytopes in this figure were added on top by the author. 
All other writing, figures, and mathematical content was done without the assistance of AI tools.

\printbibliography

\end{document}